\pdfoutput=1                      

\documentclass[reqno,12pt]{amsart}

\usepackage[accsupp]{axessibility}    

\usepackage{amscd,amsfonts,mathrsfs,amsthm,amssymb, amsmath,mathtools}
\usepackage{upgreek}
\usepackage{csquotes}
\usepackage{enumerate}
\usepackage{bbm}
\usepackage{multicol}
\usepackage{stmaryrd,color}
\usepackage{array}
\usepackage{ae}
\usepackage{accents}
\usepackage{tikz-cd}
\usepackage{epsfig}
\usepackage[e]{esvect}
\usepackage[nobysame]{amsrefs}
\usepackage[margin=1in]{geometry}
\usepackage[toc,title,page]{appendix}
\usepackage{hyperref}
\hypersetup{colorlinks=true,linkcolor=blue,filecolor=blue,urlcolor=blue, citecolor=blue}

\let\oldtocsection=\tocsection
\let\oldtocsubsection=\tocsubsection
\let\oldtocsubsubsection=\tocsubsubsection
\renewcommand{\tocsection}[2]{\hspace{0em}\oldtocsection{#1}{#2}}
\renewcommand{\tocsubsection}[2]{\hspace{1em}\oldtocsubsection{#1}{#2}}
\renewcommand{\tocsubsubsection}[2]{\hspace{2em}\oldtocsubsubsection{#1}{#2}}

\def\equationcolor {\color{black}}
\def\textcolor     {\color{black}}

\def\bcoleq    {\begin{equation}\equationcolor}
\def\ecoleq    {\textcolor\end{equation}}
\def\bcoleqn   {\equationcolor\begin{eqnarray}}
\def\ecoleqn   {\end{eqnarray}\textcolor}

\def\C        {\mathbb{C}}
\def\S        {\mathbb{S}}

\def\a{\alpha}

\def\Ker{\operatorname{Ker}}

\def\span{\operatorname{span}}

\def\and{\quad\text{and}\quad}
\def\and{\quad\text{and}\quad}

\def\det{\operatorname{det}}
\def\R{\mathbb{R}}

\newcommand{\disp}{\displaystyle}

\newcommand{\X}{\mathcal{X}}

\DeclareMathOperator*{\Id}{Id}

\DeclareMathOperator*{\rank}{rank}

\newtheorem{theorem}{Theorem}[section]

\newtheorem{conjecture}[theorem]{Conjecture}
\newtheorem{lemma}[theorem]{Lemma}

\newtheorem*{thmain}{Main Theorem}

\newtheorem{proposition}[theorem]{Proposition}

\theoremstyle{definition}
\newtheorem*{assumption*}{$\lambda_{1}$-Condition}
\theoremstyle{definition}

\theoremstyle{definition}

\theoremstyle{definition}

\def\pproof#1{\@ifnextchar[\opargproof
{\opargproof[\it Proof of #1.]}}
\def\opargproof[#1]{\par\noindent {\bf #1 }}

\makeatother

\numberwithin{equation}{section}

\begin{document}

\title[Harmonic maps between spheres]{Every homotopy class of maps \(\S^3 \to \S^2\) has a harmonic representative}
\author[Q. Guo]{\textsc{Q. Guo}}
\author[M. Magliaro]{\textsc{M. Magliaro}}
\author[L. Mari ]{\textsc{L. Mari}}
\author[A. Savas-Halilaj]{\textsc{A. Savas-Halilaj}}

\address{Qi Guo \newline
School of Mathematics,
Renmin University of China,
100872, Beijing, P.R. China \newline
{\sl e-mail:} {\bf qguo@ruc.edu.cn}
}

\address{Marco Magliaro \newline
Dipartimento di Scienza e Alta Tecnologia,
Universit\`a degli Studi dell'Insubria,
22100 Como, Italy\newline
{\sl e-mail:} {\bf marco.magliaro@uninsubria.it}
}

\address{Luciano Mari \newline
Dipartimento di Matematica ``Federigo Enriques",
Universit\`a degli Studi di Milano,
20133 Milano, Italy\newline
{\sl e-mail:} {\bf luciano.mari@unimi.it}
}

\address{Andreas Savas-Halilaj\newline
{Department of Mathematics,
Section of Algebra \!\&\! Geometry, \!\!
University of Ioannina,
45110 Ioannina, Greece} \newline
{\sl E-mail:} {\bf ansavas@uoi.gr}
}

\renewcommand{\subjclassname}{  \textup{2000} Mathematics Subject Classification}

\parindent = 0 mm
\hfuzz     = 6 pt
\parskip   = 3 mm
\date{}

\begin{abstract}
We investigate the existence problem for harmonic maps $f : \S^3 \to \S^2$ between round spheres. In particular, we show that every homotopy class of such maps admits a smooth harmonic representative. For homotopy classes whose Hopf invariant satisfies $|{\rm Hopf}(f)|\ge 2$, even for perfect squares, the constructed map does not factor through the Hopf fibration.
\end{abstract}

\maketitle
\setcounter{tocdepth}{2}
\section{Introduction}
Determining which homotopy classes of maps between round spheres contain harmonic representatives is a classical problem in 
harmonic map theory. In this paper, we address this question for maps from $\S^3$ to $\S^2$.
We write
$$
\begin{array}{l}
\disp \S^3\doteq\{(z_1,z_2)\in\C^2:|z_1|^2+|z_2|^2=1\} \\[0.3cm]

\S^2\doteq\{(w,s)\in\C\times\R:|w|^2+s^2=1\},
\end{array}
$$
and equip both spheres with their standard round metrics and outward
orientations. The homotopy class of a continuous map $f:\S^3\to\S^2$ is completely
determined by an integer, called its {\em Hopf invariant} and denoted
by ${\rm Hopf}(f)$. For a smooth map, this invariant has a geometric
interpretation: it is the linking number of the inverse images of two
distinct regular values, with their induced orientations. The Hopf
invariant gives the identification
$$
[\S^3,\S^2]\cong\pi_3(\S^2)\cong\mathbb Z.
$$
The standard {\em Hopf fibration} $\pi:\S^3\to\S^2$, given by
$$
\pi(z_1,z_2)\doteq (2z_1\overline{z_2},|z_1|^2-|z_2|^2),
$$
satisfies ${\rm Hopf}(\pi)=1$ and therefore represents a generator of the third homotopy group $\pi_3(\S^2)$. More generally,
precomposing $\pi$ with a smooth map $\psi:\S^3\to\S^3$ of degree $n$ gives
$$
{\rm Hopf}(\pi\circ\psi)=n.
$$
Thus every homotopy class has a smooth representative; the question
is whether it also contains a harmonic one.
The Hopf fibration provides a natural family of harmonic maps between the round spheres.
Indeed, if $\phi:\S^3\to\S^3$ is an isometry and $g:\S^2\to\S^2$ is a conformal map, then
$$
f=g\circ\pi\circ\phi
$$
is harmonic. J. Eells proposed the following factorization conjecture; see \cite{GMMSH1,wangg,baird1}.

\begin{conjecture}[Factorization conjecture]\label{C1}
Every non-constant smooth harmonic map $f:\S^3\to\S^2$ between the standard round spheres factors as $f=g\circ\pi\circ\phi,$
where $\phi:\S^3\to\S^3$ is an isometry and $g:\S^2\to\S^2$ is a conformal map.
\end{conjecture}

As ${\rm Hopf}(\pi)=1$, such a factorization would imply
$$
{\rm Hopf}(f) =\deg(\phi)(\deg g)^2=\pm(\deg g)^2.
$$
Thus the absolute value of the Hopf invariant would necessarily be a perfect square. This leads to the following weaker
conjecture, proposed by W. Ding and Eells \cite{wangg}:

\begin{conjecture}[Hopf invariant conjecture]\label{C2}
Any non-constant, smooth harmonic map $f:\S^3\to\S^2$ between the standard round spheres satisfies
${\rm Hopf}(f)=\pm n^2$, for some $ n\in\mathbb N\cup \{0\}.$
\end{conjecture}

The existence of a harmonic map with Hopf
invariant $2$ was already raised as a question
in \cite{smith1972}.
Conjecture~\ref{C1} implies Conjecture~\ref{C2}.
However, a harmonic map that does not factor
through a Hopf fibration could still have
square absolute Hopf invariant, thereby
disproving Conjecture~\ref{C1} without
disproving Conjecture~\ref{C2}.

Very recently, the factorization conjecture was disproved in \cite{earp,GMSM}. More precisely, in \cite{GMSM} we provided full details of an AI-generated construction of a smooth harmonic map which does not factorize through the Hopf fibration. We also improved some technical parts and showed that the constructed map has Hopf invariant in $\{0, \pm 6\}$. On the other hand, with different tools Hirst, Platt, S\'a Earp, and Stein \cite{earp} constructed further harmonic maps with Hopf invariant any number in $\{2,3,4,5,6\}$. In particular, they also disproved the perfect-square conjecture. Before these counterexamples, Eells's conjectures had
been supported by several rigidity results under additional geometric, symmetry or variational assumptions. Early contributions 
included the work of Escobales \cite{Escobales1975} on Riemannian submersions and of Baird and Wood \cite{BairdWood1988} on harmonic morphisms. Wang \cite{wangg} subsequently 
investigated maps invariant under circle actions. Related geometric questions were studied by Heller \cite{Heller2011}
for conformal fibrations and by Fourtzis, Markellos and Savas-Halilaj \cite{FourtzisEtAl2023} for great-circle fibrations. A variational approach was 
pursued by Rivi\`ere \cite{Riviere2023} and, more recently, Chen, Wang and Zhang \cite{ChenWangZhang2026} through the study
of the Morse index. Further progress came from the pinching and rigidity
results of Georgakopoulos, Magliaro, Mari and Savas-Halilaj, and from the work of Gianocca, Guerra and Ziener 
\cite{GianoccaEtAl2026} on minimizing $0$-homogeneous extensions. We refer the reader to  \cite{GMMSH1,GMMSH} for a detailed account of these results.

Our main result provides a complete negative answer to both conjectures, by showing that every homotopy class of maps between the round spheres $\S^3$ and $\S^2$
contains a smooth harmonic representative. Moreover, for classes with $|{\rm Hopf}(f)|\ge 2$ (i.e. even for perfect squares), such critical points do not factorize through the Hopf fibration.

\begin{thmain}\label{thm:main}
For every $n\in\mathbb Z$, there exists a smooth harmonic map $f:\S^3\to\S^2$ between the
standard round spheres such that ${\rm Hopf}(f)=n.$ Moreover, for any $|n|\geq 2$,
there exists a smooth harmonic map
with Hopf invariant $n$ that does not factor through the Hopf fibration.
\end{thmain}

Compared to the proofs in \cite{earp,GMSM}, the arguments we present below are simpler and can be easily verified. Most likely, the present techniques can be applied to provide nontrivial critical points to other relevant geometric problems. 

The paper is organized as follows. We begin with the topological and analytic preliminaries,
including the Hopf invariant and Hopf lifts. Next, we introduce the symmetries used in our construction, parametrized by a natural number $n$, and show that they determine the
Hopf invariant of every smooth map in the corresponding class. We then establish the existence and smoothness of energy minimizers in such symmetry classes. Finally, we combine these results to prove the main theorem.

{\bf AI disclosure.} This paper originated from interactions with a LLM, 
which suggested the symmetry class and the use of Bethuel's regularity theorem. Any AI input has then been revised, elaborated and expanded by the authors, who take full responsibility for the final outcome.

\section{The Hopf fibration and Hopf lifts}
In this section, we recall the construction of the Hopf fibration and the definition of the Hopf 
invariant. We then establish the existence of smooth Hopf lifts and relate their degree to the Hopf invariant. Finally, we define and study the symmetry class $\X_n$, determining both the factorization properties of its (harmonic) elements and their Hopf invariant. 

\subsection{The Hopf fibration and the Hopf invariant}
In his seminal papers \cite{Hopf31,Hopf35}, H. Hopf constructed
maps between spheres that are not homotopic to a constant map.
We recall the geometric construction of the classical example
from $\S^3$ to $\S^2$. Regard $\S^3$ as the unit sphere in $\C^2$, equipped with the
standard orthogonal complex structure
\begin{equation}\label{standcp}
J(z_1,z_2)\doteq (iz_1,iz_2).
\end{equation}
The associated unit tangent vector field on $\S^3$ is
\[p\in \S^3\rightarrow \zeta_p\doteq -J(p)\in T_p\S^3.\]
Its integral curve passing through a point $p\in\S^3$ is the great circle $\gamma_p:\R\to\S^3$ given by
$$
\gamma_p(t)\doteq e^{-it}p.
$$
Declare two points of $\S^3$ to be equivalent if they lie on the same integral curve of $\zeta$.
These curves are the orbits of a free circle action, and the quotient $\S^3/\sim$ is naturally
identified with $\C\mathbb P^1$, which is diffeomorphic to $\S^2$. The resulting quotient
projection $\pi:\S^3\to\S^2$ is called the {\em Hopf map}. With a suitable identification
of the quotient with the unit sphere $\S^2\subset\C\times\R$, it is given by
\begin{equation}\label{hopfmap}
\pi(z_1,z_2)\doteq (2z_1\overline{z_2},|z_1|^2-|z_2|^2).
\end{equation}
Endow $\S^3$ and $\S^2$ with their outward orientations from the standard ones of $\R^4$ and $\R^3$, and introduce on $\S^3$ the coordinates
$(t,\theta_1,\theta_2)\in(0,\pi/2)\times(0,2\pi)\times(0,2\pi)$
by
$$
z_1=e^{i\theta_1}\cos t\and z_2=e^{i\theta_2}\sin t,
$$
and on $\S^2$ the coordinates $(r,\varphi) \in (0,\pi) \times (0,2\pi)$ by 
\[
w=e^{i\varphi}\sin r\and s=\cos r.
\]
In these coordinates, the Hopf fibration takes the form
$$
\pi(z_1,z_2)=\bigl(e^{i(\theta_1-\theta_2)}\sin(2t),\cos(2t)\bigr).
$$
Thus, the spherical coordinates of $\pi(z_1,z_2)$ are given by
$$
r=2t\and \varphi=\theta_1-\theta_2\pmod{2\pi}.
$$
Therefore, the pull-back of the area form $d\mu_{\S^2}$ satisfies
$$
\pi^*d\mu_{\S^2}=2\sin(2t)\,dt\wedge(d\theta_1-d\theta_2).
$$
Direct computation shows that at each point $z \in \S^3$ the differential $d\pi_z : \zeta_z^\perp \to T_{\pi(z)}\S^2$ is a conformal map with conformal factor $2$. Thus,
multiplying the target metric by $1/4$ makes $\pi$ a Riemannian submersion; equivalently,
$$
\tfrac12\pi \ : \ \S^3\to\S^2(1/2)
$$
is a Riemannian submersion. Let $\eta$ be the metric dual
of the Hopf vector field $\zeta_z=-iz$, namely
$$
\eta_z(X)\doteq\langle-iz,X\rangle=-\operatorname{Im}\big(\overline{z_1}X_1+\overline{z_2}X_2\big),
\qquad X=(X_1,X_2)\in T_z\S^3\subset T_z\C^2,
$$
 i.e. 
 \[
 \eta = i(\bar z_1 dz_1 + \bar z_2 dz_2) , \qquad \forall z\in \S^3.
 \]
We have that
$$
\eta=- (\cos^2 t) d\theta_1- (\sin^2t) \,d\theta_2
\and
d\eta=\sin(2t)\,dt\wedge(d\theta_1-d\theta_2).
$$
Denote by
$$
\omega=\frac{1}{4\pi}d\mu_{\S^2}
$$
the normalized area form of the unit sphere.
Consequently,
\begin{equation}\label{eq_Hopf_lift_curvature}
d\eta=\frac{\pi^*d\mu_{\S^2}}{2}=2\pi\,(\pi^*\omega).
\end{equation}
Both sides are smooth forms, so the identity extends
to all of $\S^3$. With respect to the outward orientation of $\S^3$, we have
$$
d\mu_{\S^3}=-\cos t\sin t\,dt\wedge d\theta_1\wedge d\theta_2.
$$
Moreover, 
\begin{equation}\label{eq_etaevolume}
\eta \wedge d\eta = - \sin(2t) dt \wedge d\theta_1 \wedge d\theta_2 = 2 d\mu_{\S^3}.
\end{equation}
We next determine how $\eta$ transforms under multiplication by a variable phase. Let 
$U\subset\S^3$ be open, and let $g=(g_1,g_2):U\to\S^3$, $\varphi:U\to\R$ be smooth maps.
For $x\in U$ and $X\in T_xU$,
differentiation gives
$$
d(e^{i\varphi}g)_x(X)=e^{i\varphi(x)}\big(dg_x(X)+i\,d\varphi_x(X)g(x)\big).
$$
Using $|g|=1$ and the definition of $\eta$, we obtain, with all quantities evaluated at $x$,
$$
\big((e^{i\varphi}g)^*\eta\big)(X)=-\sum_{k=1}^{2}\operatorname{Im}
\big(\overline{g_k}\,dg_k(X)+i\,d\varphi(X)|g_k|^2\big)
=(g^*\eta)(X)-d\varphi(X).
$$
Thus
\begin{equation}\label{eq_Hopf_lift_phase}
(e^{i\varphi}g)^*\eta=g^*\eta-d\varphi.
\end{equation}
For a smooth map $f:\S^3\to\S^2$,
the vanishing of $H^2_{\mathrm{dR}}(\S^3)$ allows us to
choose a smooth $1$-form $\a$ satisfying $d\a=f^*\omega.$
The {\em Hopf invariant} of $f$ is given by Whitehead's
integral formula \cite{Whitehead1947}, that is
$$
{\rm Hopf}(f)\doteq\int_{\S^3}\a\wedge d\a.
$$
see also \cite[pp.227-239]{BottTu}. This integer is independent of the choice of $\a$ and
depends only on the homotopy class of $f$. For the Hopf
map in \eqref{hopfmap}, we have
$${\rm Hopf}(\pi)=1.$$
For smooth maps $F:\S^3\to\S^3$ and $g:\S^2\to\S^2$, the Hopf invariant satisfies
\begin{equation}\label{eq_Hopf_compo}
{\rm Hopf}(g \circ \pi\circ F)= (\deg(g))^2\deg(F),
\end{equation}
see for example \cite[Section~4.B, Exercise~1]{Hatcher} and \cite{BottTu}.

\subsection{Hopf lifts and their invariants}
We give a detailed proof of the smooth lifting result of
Hardt and Rivi\`ere \cite[Lemma~2.1, pp.~301-302]{HR},
specialized to maps from $\S^3$ to $\S^2$ and written with
our normalizations. Consider the Hopf map
$$\pi:\S^3\subset\C^2\to\S^2\subset\C\times\R$$
given in \eqref{hopfmap}, and let $\omega \in \Omega^2(\S^2)$, $\eta \in \Omega^1(\S^3)$ be as in the previous section. Given a smooth map $f : \S^3 \to \S^2$, a (smooth) \emph{Hopf lift} of $f$ is a smooth map $F : \S^3 \to \S^3$ such that the following diagram commutes:
\begin{center}
\begin{tikzcd}[row sep=large, column sep=large]
& \S^3 \arrow[d, "\pi"] \\
\S^3 \arrow[ur, dashed, "F"] \arrow[r, "f"']
& \S^2
\end{tikzcd}
\end{center}

\begin{lemma}\label{lem_Hopf_lifting}
Let $f:\S^3\to\S^2$ be a smooth map and let $a\in\Omega^1(\S^3)$ satisfy $da=f^*\omega$.
Then:
\begin{enumerate}[\rm(1)]
\item There exists a Hopf lift $F:\S^3\to\S^3$ such that $F^*\eta=2\pi a.$
\medskip
\item All Hopf lifts of $f$ are precisely the maps
$$
F_\theta(x)=e^{i\theta(x)}F(x),\quad\text{with }\, \theta\in C^\infty(\S^3,\R),
$$
and their pullbacks of $\eta$ satisfy
$$
F_\theta^*\eta=2\pi a-d\theta
$$
In particular, $F_\theta^*\eta=2\pi a$ if and only if $\theta$ is constant. Thus, for a fixed
$a\in\Omega^{1}(\S^3)$, the lift is unique up to multiplication by a constant element of $\S^1$.
 \medskip
\item
With the spheres endowed with their outward
orientations, the degree of every Hopf
lift of $f$ equals the Hopf invariant of $f$.
Thus,
$$
{\rm deg} (F_\theta)={\rm deg} (F)={\rm Hopf}(f)
$$
for every $\theta\in C^\infty(\S^3,\R)$.
\end{enumerate}
\end{lemma}

\begin{proof}
We first prove (2). Let $U\subset\S^3$ be a simply connected open set and let $F_1,F_2:U\to\S^3$ be
two Hopf lifts of $f|_U$. Then there exists a smooth map $\lambda:U\to\S^1$ such that $F_2=\lambda F_1.$
As $U$ is simply connected, we can write $\lambda=e^{i\theta}$ for some
$\theta\in C^\infty(U,\R)$. By \eqref{eq_Hopf_lift_phase}, we obtain
$F_2^*\eta=F_1^*\eta-d\theta.$ Hence, if $F_1^*\eta=F_2^*\eta$, then $\theta$ is constant on $U$. Taking $U=\S^3$ and $F_1=F$,
where $F$ is the lift in (1), yields assertion (2).

The assertion (3) readily follows from \eqref{eq_Hopf_compo} and $\pi \circ F_\theta = f$ for each $\theta \in C^\infty(\S^3)$.

Finally, we prove (1), splitting the argument in two steps.

\vspace{0.3cm}

{\bf Step 1:} Consider the pullback of the Hopf bundle along $f$,
$$
P_f\doteq
\big\{(x,z)\in\S^3\times\S^3:f(x)=\pi(z)\big\},
$$
with the natural projections $p:P_f\to\S^3$ and $q:P_f\to\S^3$ given by
$p(x,z)=x$ and $q(x,z)=z,$ respectively. By definition,
$$
\pi\circ q=f\circ p.
$$
We claim that lifts $F : \S^3 \to \S^3$ are in $1$-$1$ correspondence to global sections $s :\S^3 \to P_f$ of $P_f$. Indeed, any Hopf lift $F$ generates a global section of $P_f$ via the formula
\[
s_F(x) = (x,F(x)).
\]
Vice versa, if $s:\S^3\to P_f$ is a section, then
$p\circ s=\operatorname{id}_{\S^3}$, whence
$$
s(x)=(x,F(x))\and F=q\circ s.
$$
The relation
$$\pi\circ q=f\circ p$$
gives
$$
\pi\circ F=\pi\circ q\circ s=f\circ p\circ s=f.
$$
Thus $F$ is a smooth Hopf lift of $f$. It therefore remains to construct a global smooth section of $P_f$, which we do in the next step.

{\bf Step 2:} Let $N,S$ be two antipodal points of $\S^3$ and define
\[
U_1 = \S^3 \backslash \{S\} \and U_2 = \S^3 \backslash \{N\}.
\]
As each $U_j$ is contractible, the restricted
principal $\S^1$-bundle
$p:p^{-1}(U_j)\to U_j$ is trivial. Therefore, $f$ admits lifts 
$F_j : U_j \to \S^3$, $j \in \{1,2\}.$
Since $U_1 \cap U_2$ is simply connected (it retracts to $\S^2$), the two lifts relate as
\[
F_2 = e^{i\theta} F_1 \qquad \text{for some } \, \theta \in C^\infty(U_1 \cap U_2,\R).
\]
Therefore, 
\[
F_2^* \eta = F_1^*\eta - d\theta,
\]
whence, the forms $\{F_j^*d\eta\}$ agree on $U_1 \cap U_2$ and give rise to a globally defined $2$-form on $\S^3$. Since $H^2_{\mathrm{dR}}(\S^3)=0$, there exists $\alpha \in \Omega^1(\S^3)$ such that 
\[
d\alpha = F_j^*d\eta \qquad \text{on } \, U_j. 
\]
Thus, the form $F_j^* \eta -\alpha$ is closed on $U_j$, and therefore exact. Hence, there exist $\beta_j \in C^\infty(U_j)$ such that
\[
F_j^* \eta -\alpha = d\beta_j.
\]
We can therefore define 
\[
\hat F_j \doteq e^{i \beta_j} F_j \ : \ U_j \to \S^3.  
\]
Note that $\hat F_j$ is a Hopf lift of $f$ on $U_j$, and that 
\[
\hat F_j^* \eta = F_j^*\eta - d\beta_j = \alpha \qquad \text{on } \, U_j
\]
By (2), on the connected set $U_1 \cap U_2$ we have 
$\hat F_2 = e^{i t} \hat F_1,$ for some $t \in \R$. Thus, we can define $\hat F : \S^3 \to \S^3$ by
\[
\hat F \doteq \left\{ \begin{array}{ll}
\hat F_1 & \quad \text{on } \, U_1, \\[0.2cm]
e^{-i t} \hat F_2 & \quad \text{on } \, U_2.
\end{array}\right.
\]
The map $\hat F$ is well-defined and smooth, and it is a Hopf lift of $f$. Moreover, $\hat F^* \eta = \alpha$ on $U_1$ while on $U_2$
\[
\hat F^* \eta = (e^{-it} \hat F_2)^*\eta = \hat F_2^*\eta = \alpha.
\]
We therefore have
$$\hat F^*\eta = \alpha\qquad\text{on }\, \S^3.$$
Next, since 
\[
d\alpha = \hat F^* d\eta = 2 \pi \hat F^* \pi^*\omega = 2 \pi f^*\omega = 2 \pi da,
\]
the form $\alpha - 2\pi a$ is closed on $\S^3$, hence there exists $\tau \in C^\infty(\S^3,\R)$ such that 
\[
\alpha - 2\pi a = d \tau.
\]
It follows that setting $F = e^{i \tau} \hat F,$ then $F$ is a Hopf lift of $f$ and 
\[
F^*\eta = \hat F^*\eta - d\tau = 2 \pi a.
\]
Thus, $F$ is the desired lift.
\end{proof}

\subsection{The symmetry class}
We introduce the symmetry class in which we will construct our examples. Fix an integer 
$n\geq1$. Consider the circle action $\varrho_t:\S^3\to\S^3$, $t\in\R$, and 
the involution $h:\S^3\to\S^3$ defined by
$$
\varrho_t(z_1,z_2)\doteq (e^{it}z_1,e^{int}z_2)
\and
h(z_1,z_2)=(z_1,-z_2),
$$
and denote by $\xi$ the infinitesimal generator of $\varrho_t$:
$$
\xi_z=\frac{d}{dt}\Big|_{t=0}\varrho_t(z)=(iz_1,inz_2).
$$
On $\S^2\subset\C\times\R$, let $R_\theta:\S^2\to\S^2$, $\theta\in\R$, be the 
rotations
$$
R_\theta(w,s)\doteq (e^{i\theta}w,s),
$$
and let $\sigma:\S^2\to\S^2$ be the reflection
$$
\sigma(w,s)\doteq (w,-s).
$$
We define
$$
\mathcal X_n\doteq
\big\{
f\in W^{1,2}(\S^3,\S^2) \ : \ f\circ\varrho_t=R_{2nt}\circ f, \,\, \forall t\in\R,\,\,\,\text{and} \,\,\ f\circ h=\sigma\circ f \big\},
$$
where the symmetry identities are understood almost everywhere.
\begin{lemma}\label{lem:nonempty}
The class $\mathcal X_n$ contains a smooth map and no constant maps.
\end{lemma}

\begin{proof}
Consider the map $\hat{f}_n:\S^3\to\S^2$ given  by
$$
\hat{f}_n(z_1,z_2)\doteq \left(\frac{z_1^{2n}+z_2^2}{|z_1|^{2n}+|z_2|^2},
\frac{2\,\operatorname{Im}(z_1^n\overline{z_2})}{|z_1|^{2n}+|z_2|^2}\right).
$$
Its denominator is strictly positive on $\S^3$, so $\hat{f}_n$ is smooth. Moreover, the identity
$$
|z_1^{2n}+z_2^2|^2 +4\big(\operatorname{Im}(z_1^n\overline{z_2})\big)^2
=(|z_1|^{2n}+|z_2|^2)^2
$$
shows that $\hat{f}_n$ takes values in $\S^2$. Under $\varrho_t$, both $z_1^n$ and $z_2$ 
are multiplied by $e^{int}$, whereas under $h$, only
$z_2$ changes sign. Consequently, for any $t\in\R$ we have
$$
\hat{f}_n\circ\varrho_t=R_{2nt}\circ \hat{f}_n \and \hat{f}_n\circ h=\sigma\circ \hat{f}_n.
$$
Thus $\hat{f}_n\in\mathcal X_n$. Finally, suppose that a constant map
$f\equiv(\psi,u)$ belongs to $\mathcal X_n$. The circle symmetry forces $\psi=0$, and hence $u=\pm1$. The reflection symmetry gives $u=-u$, a contradiction.
\end{proof}

\begin{proposition}\label{nonHopf}
For $n\geq 2$, no smooth nonconstant harmonic map $f\in\mathcal X_n$ factors through a Hopf fibration, that is, there does not exist a conformal map $g: \S^2 \rightarrow \S^2$, and an isometry $\phi:\S^3\rightarrow \S^3$ such that $f=g\circ\pi\circ \phi$.
\end{proposition}
\begin{proof} We argue by contradiction, so we assume that there exist a nonconstant conformal map $g:\S^2\to\S^2$ and an isometry $\phi$ such that  $f=g\circ\pi\circ \phi$.
Set $T\doteq \phi^{-1}\circ J\circ \phi$, where
$J$ is the complex structure on $\mathbb{C}^2$ given in \eqref{standcp}. Note that $T^2=-{\rm Id}$.
The vector field $z\rightarrow -Tz$ generates the fiber of $\pi\circ \phi$, that is $df_z (Tz)=0$.
Since $g$ is conformal and nonconstant, the zero set of its differential consists of finitely many points
$y_1,\dots,y_k$. Define
$$\Sigma\doteq (\pi\circ\phi)^{-1}(\{y_1,\dots,y_k\}).$$
At every point $z\in\S^3\backslash \Sigma$, we have
\[\rank df_z=2 \and \Ker df_z=\span\{Tz\}. \]
Taking the differential on both sides of $f\circ \varrho_t=R_{2nt}\circ f$, we obtain
\[df_{\varrho_t (z)}\circ \varrho_t (Tz)=R_{2nt}\circ df_z(Tz)=0.\]
As long as $\varrho_t(z)\notin\Sigma,$ this implies
$$
\varrho_t (  T z)\in \Ker df_{\varrho_t (z)}=\span\{T\varrho_t(z)\},
$$
so $\varrho_t (  T z) = \pm T\varrho_t(z)$. Taking into account that $\varrho_0=\Id$, by continuity we deduce that 
\[
\varrho_t\circ T=T\circ \varrho_{t} 
\]
whenever $z\in\S^3$, $t > 0$ satisfy $\varrho_s(z)\notin\Sigma$ for $s \in [0,t]$. Differentiating with respect to $t$ at $t=0$, we obtain
\[T\circ \xi=\xi\circ T\qquad\text{on }\,\S^3\backslash\Sigma,\]
where $\xi(z_1,z_2)\doteq (iz_1, inz_2)$ is the infinitesimal generator of $\varrho_t$.
By continuity and since $\Sigma$ is closed and meager, the preceding commutation holds on the entire $\S^3$.
Therefore,
\[T\circ \xi^2= \xi \circ T\circ \xi=\xi^2\circ T.\]
Since $\xi^2=\text{diag}(-I_2, -n^2 I_2)$, we have 
\[\Ker (\xi^2+I)=P\doteq \mathbb{C}\times \{0\}. \]
For $x\in P$, the identity $(\xi^2\circ T) x=(T\circ \xi^2) x=-Tx$, implies  $Tx\in P$. Consequently, 
\[T(P)= P.\]
Consider the circle
$$C\doteq P\cap \S^3=\{(e^{i\theta},0):\theta\in \mathbb{R}\},$$
and choose $z_0\doteq (1,0)\in C$. It is easy to see that $T|_P=\pm J|_P$. Since
$$(J\circ \phi)(z_0)=(\phi\circ T)(z_0)=\pm (\phi\circ J)(z_0),$$
for any $z=(e^{i\theta},0)\in C$, we have 
\[ 
     \phi (z)= \cos \theta\, \phi (z_0)+\sin \theta\, \phi (J z_0)
    =\cos \theta\, \phi (z_0)\pm\sin \theta \, J\phi(z_0)
   = e^{\pm i\theta}\phi (z_0).
\]
This implies that $\phi (C)=\{e^{\pm i\theta} \phi (z_0):\theta\in \mathbb{R}\}$ is a fiber of the Hopf fibration. Then, we have  $(\pi\circ \phi) (z)=(\pi\circ \phi) (z_0)$, for any $z\in C$. Therefore, $f$ is constant along $C$. 
Since $f\circ h=\sigma \circ f$, we have $f(z_0)=(w,0)$, $w\neq 0$. Moreover, we have 
\[f(e^{it},0)=R_{2nt}\circ f(z_0)=(e^{2nit}w,0),\]
which is not a constant along $C$ when  $n\neq 0$, contradiction. 
\end{proof}

We shall compute the Hopf invariant of a map $f \in \X_n$. Because of (3) in Lemma \ref{lem_Hopf_lifting}, it is enough to compute the degree of a Hopf lift $F_\theta$. From \eqref{eq_etaevolume}: 
\[
\deg(F_\theta) \doteq \frac{1}{|\S^3|} \int_{\S^3} F_\theta^* d\mu_{\S^3} = \frac{1}{4 \pi^2} \int_{\S^3} F_\theta^*(\eta \wedge d\eta). 
\]
In view of the symmetries of $f$ and $F_\theta$, it is convenient to choose a suitable $\theta$ so that $F=F_\theta$ behaves well with respect to the flow $\varrho_t$. 

\begin{lemma}\label{lem:normalized-lift}
Let $f\in\mathcal X_n$ be smooth. There is a unique integer $\kappa$ such that $f$ admits a smooth Hopf lift $F=(F_1,F_2):\S^3\subset\C^2\to\S^3\subset\C^2$ satisfying
\begin{equation}\label{eq_niceF_state}
F(\varrho_t (z))=\big(e^{i(\kappa+2n)t}F_1(z),e^{i\kappa t}F_2(z)\big)
\end{equation}
for every $z\in\S^3$ and $t\in\R$. Necessarily, $\kappa=-n$.
\end{lemma}

\begin{proof}
By Lemma \ref{lem_Hopf_lifting}, choose a smooth Hopf lift $\hat F=(\hat F_1,\hat F_2)$ of $f$.
The identity
$$
\pi(e^{2nit}w_1,w_2)
=R_{2nt}\big(\pi(w_1,w_2)\big),
$$
together with $f\circ\varrho_t=R_{2nt}\circ f$ implies
\begin{equation}\label{eq_identi}
\pi (e^{2int}\hat F_1(z), \hat F_2(z)) = R_{2nt}( \pi \circ \hat F(z)) = f\circ\varrho_t(z) = \pi \circ \hat F(\varrho_t(z)).
\end{equation}
By \eqref{eq_identi}, the vectors $d\hat F(\xi)$ and
$(2ni\hat F_1,0)$ have the same image under $d\pi$.
Their difference is therefore tangent to the Hopf fiber, whose tangent space at $\hat F(z)$
is spanned by $i\hat F(z)$. Hence there is a smooth real function $\lambda$ on $\S^3$ such that
$$
d\hat F(\xi)=(2ni\hat F_1,0)+i\lambda \hat F.
$$
Integrating along the orbits of $\varrho_t$ gives
\begin{equation}\label{eq_hatF}
\hat F(\varrho_t (z))=\exp\left(i\int_0^t\lambda(\varrho_s (z))\,ds\right)
\big(e^{2nit}\hat F_1(z),\hat F_2(z)\big).
\end{equation}
Taking $t=2\pi$ and using $|\hat F|=1$, we obtain
$$
\kappa(z)\doteq \frac{1}{2\pi}\int_0^{2\pi} \lambda(\varrho_s (z))\,ds\in\mathbb Z.
$$
This integer depends continuously on $z$, so it is constant on the connected sphere. 
Denote this constant integer by $\kappa$. From \eqref{eq_hatF}, for each $\chi \in C^\infty(\S^3)$ we have that 
\[
F \doteq e^{i\chi} \hat F
\]
satisfies
\begin{equation}\label{eq_niceF}
F(\varrho_t(z)) = \exp\left(i \left[ \chi(\varrho_t(z)) - \chi(z) + \int_0^t\lambda(\varrho_s (z))\,ds \right]\right)
\big(e^{2nit}F_1(z),F_2(z)\big).
\end{equation}
Define
$$
\chi(z)\doteq - 
\frac{1}{2\pi}\int_0^{2\pi}
s\, \lambda(\varrho_s (z))\,ds
$$
Using the group property
$\varrho_t\circ\varrho_s=\varrho_{t+s}$ and the $2\pi$-periodicity of $\varrho_s$, we obtain
\[
\begin{array}{lcl}
\chi(\varrho_t(z)) - \chi(z) & = & \disp 
\frac{1}{2\pi}\int_0^{2\pi}
s\,\big(\lambda(\varrho_s(z)) -\lambda(\varrho_{t+s}(z))\big)\,ds \\[0.5cm]
& = & \disp 
\frac{1}{2\pi} \left[\int_0^{2\pi}
s\, \lambda(\varrho_s(z))ds - \int_{t}^{2\pi+t} (s-t) \, \lambda(\varrho_s(z)) ds\right] \\[0.5cm]
& = & \disp 
\frac{1}{2\pi} \left[\int_0^{t}
s\, \lambda(\varrho_s(z))ds - \int_{2\pi}^{2\pi + t} s\, \lambda(\varrho_s(z))ds + t \int_{t}^{2\pi+t} \lambda(\varrho_s(z)) ds\right] \\[0.5cm]
& = & \disp 
\frac{1}{2\pi} \left[-2\pi \int_{0}^{t} \lambda(\varrho_s(z))ds + 2\pi \kappa t\right] = \kappa t -\int_{0}^{t} \lambda(\varrho_s(z))ds.
\end{array}
\]
Inserting into \eqref{eq_niceF} we obtain 
\[
F(\varrho_t(z)) = e^{i\kappa t}\big(e^{2nit}F_1(z),F_2(z)\big), 
\]
hence there exists at least one lift satisfying \eqref{eq_niceF_state}. 
To prove uniqueness of $\kappa$, suppose that $F^{(1)}$ and $F^{(2)}$ are two such lifts, with integers $\kappa_1$ and $\kappa_2$.
By Lemma \ref{lem_Hopf_lifting}(2), there is a
smooth function $\theta:\S^3\to\R$ such that
$$
F^{(2)}=e^{i\theta}F^{(1)}.
$$
By the expressions of $F^{(1)}$ and $F^{(2)}$, we get
\[
e^{i\kappa_2 t}\big(e^{2nit}F^{(2)}_1(z),F^{(2)}_2(z)\big)=e^{i(\theta\circ\varrho_t+\kappa_1t)}\big(e^{2nit}F^{(1)}_1(z),F^{(1)}_2(z)\big). 
\]
Differentiating in $t$ at $t=0$ we get that
$$
\xi\theta=\kappa_2-\kappa_1.
$$
Integrating over a full period of $\varrho_t$ yields
$$
0=\theta(\varrho_{2\pi}(z))-\theta(z)=2\pi(\kappa_2-\kappa_1).
$$
Thus $\kappa_1=\kappa_2$. It remains to use the reflection symmetry. The identity
$$
\sigma\big(\pi(w_1,w_2)\big)=\pi(\overline{w_2},\overline{w_1})
$$
shows that
$$
\widetilde F=(\overline{F_2},\overline{F_1})
$$
is a smooth Hopf lift of $\sigma\circ f$. Its transformation law is
$$
\widetilde F(\varrho_t (z))
=\big(e^{-i\kappa t}\overline{F_2(z)},e^{-i(\kappa+2n)t}\overline{F_1(z)}\big),
$$
so its corresponding integer is $-\kappa-2n$.
On the other hand, $h$ commutes with $\varrho_t$.
Therefore $F\circ h$ is a smooth Hopf lift of
$$f\circ h=\sigma\circ f,$$
with corresponding integer $\kappa$. Applying the uniqueness argument above to these
two lifts gives
$$
\kappa=-\kappa-2n,
$$
and hence $\kappa=-n$. This completes the proof.
\end{proof}

Denote by $C : \S^3 \to \S^3$ the reflection $C(z_1,z_2) = (\bar z_1,z_2)$, and observe that the lift $F$ in Lemma \ref{lem:normalized-lift} satisfies
\[
C \circ F(\varrho_t(z)) = ( \overline{e^{int} F_1(z)}, e^{-int}F_2(z)) = e^{-int}(C\circ F)(z).
\]
We therefore examine the degree of maps $g : \S^3 \to \S^3$ satisfying
\begin{equation}\label{eq_ide_g}
g \circ \varrho_t = e^{i\ell t}g,
\end{equation}
for some integer $\ell$. To this aim, define
$$
\eta_n\doteq\operatorname{Im}(\overline{z_1}\,dz_1)
+\frac1n\operatorname{Im}(\overline{z_2}\,dz_2).
$$

\begin{lemma}\label{lem_basic_etan}
    The form $\eta_n$ satisfies
\[
\eta_n(\xi)=1,\qquad \mathcal L_\xi\eta_n=0,\qquad \iota_\xi d\eta_n=0,
\]
and
\[
\eta_n\wedge d\eta_n=\frac1n\eta\wedge d\eta.
\]
\end{lemma}

\begin{proof}
Using $\xi_z=(iz_1,inz_2)$, we obtain
$$
\eta_n(\xi)=|z_1|^2+\frac1n\,n|z_2|^2=1.
$$
Each summand defining $\eta_n$ is invariant under $\varrho_t$, so
$\varrho_t^*\eta_n=\eta_n$ for every $t\in\R$.
Differentiating at $t=0$ yields $\mathcal L_\xi\eta_n=0$.
Cartan's formula then gives
$$
\iota_\xi d\eta_n =\mathcal L_\xi\eta_n-d(\eta_n(\xi))=0.
$$
To verify the last identity, set $\alpha_j=\operatorname{Im}(\overline{z_j}\,dz_j)$,
$j\in\{1,2\}$. Writing $z_j=x_j+iy_j$, we have
$$
\alpha_j=x_j\,dy_j-y_j\,dx_j\and d\alpha_j=2\,dx_j\wedge dy_j,
$$
whence $\alpha_j\wedge d\alpha_j=0$. Using $\eta= -(\alpha_1+\alpha_2)$, we therefore obtain
$$
\begin{aligned}
\eta_n\wedge d\eta_n
&=\big(\alpha_1+\alpha_2/n\big)\wedge\big(d\alpha_1+d\alpha_2/n\big)
=\big(\alpha_1\wedge d\alpha_2
             +\alpha_2\wedge d\alpha_1\big)/n\\
&=(\alpha_1+\alpha_2)\wedge(d\alpha_1+d\alpha_2)/n\\
&=(\eta\wedge d\eta)/n,
\end{aligned}
$$
as claimed.
\end{proof}

We are ready to compute the degree of a map $g$ satisfying \eqref{eq_ide_g}.

\begin{lemma}\label{lem:degree}
Suppose that a smooth map $g:\S^3\to\S^3$ satisfies \eqref{eq_ide_g} for every $t\in\R$, where $\ell\in\mathbb Z$. Then $\deg(g)=\ell^2/n.$
\end{lemma}

\begin{proof}
Differentiating \eqref{eq_ide_g} gives
$$
dg_z(\xi_z)=i\ell\, g(z).
$$
Our convention for $\eta$ therefore yields
$$
(g^*\eta)_z(\xi_z)=\eta_{g(z)}(i\ell g(z))=-\ell.
$$
Set $\beta=g^*\eta+\ell\eta_n.$ Then, using Lemma \ref{lem_basic_etan} we get $\beta(\xi)=0$. Moreover, because of \eqref{eq_ide_g} we get
\[
\varrho_t^* g^* \eta = (e^{i\ell t}g)^* \eta = g^*\eta,
\]
so differentiating in $t$ yields 
$\mathcal L_\xi(g^*\eta)=0$. Together with $\mathcal L_\xi\eta_n=0$, this implies  
$\mathcal L_\xi\beta=0.$ By Cartan's formula, 
$$
\iota_\xi d\beta =\mathcal L_\xi\beta-d(\beta(\xi))=0.
$$
Consequently, and from Lemma \ref{lem_basic_etan}, $\beta$, $d\beta$ and $d\eta_n$ are horizontal, meaning that they 
vanish whenever $\xi$ is inserted as an argument. As $\xi$ is nowhere zero, the quotient
$T_z\S^3/\operatorname{span}\{\xi_z\}$ has dimension two. Thus, every
horizontal $3$-form vanishes, and in particular
$$
\beta\wedge d\eta_n=0 \and \beta\wedge d\beta=0.
$$
Using
$$g^*\eta=-\ell\eta_n+\beta,$$
we obtain
$$
g^*(\eta\wedge d\eta)=(-\ell\eta_n+\beta)\wedge(-\ell d\eta_n+d\beta)\\
=\ell^2\eta_n\wedge d\eta_n-\ell\eta_n\wedge d\beta.
$$
The last term has integral zero. Indeed, Stokes' theorem gives
$$
\int_{\S^3}\eta_n\wedge d\beta=\int_{\S^3}d\eta_n\wedge\beta
=0.
$$
The integration formula for the degree of $g$ and Lemma \ref{lem_basic_etan} allow us to conclude
$$
4\pi^2\deg(g)=\int_{\S^3}g^*(\eta\wedge d\eta)
=\ell^2\int_{\S^3}\eta_n\wedge d\eta_n
=\frac{\ell^2}{n}\int_{\S^3}\eta\wedge d\eta
=\frac{4\pi^2\ell^2}{n}.
$$
This proves the claim.
\end{proof}

\begin{theorem}\label{prop:topology}
Every smooth map $f\in\mathcal X_n$ has Hopf invariant
$${\rm Hopf}(f)=-n.$$
\end{theorem}

\begin{proof}
Applying Lemma \ref{lem:degree} to the map $C \circ F$, where $F$ is the lift in Lemma \ref{lem:normalized-lift} and $C(z_1,z_2) = (\bar z_1,z_2)$, we obtain
\[
\deg(C \circ F) = \frac{(-n)^2}{n} = n.
\]
From $\deg(C \circ F) = \deg(C)\deg(F) = -\deg(F)$ we obtain $\deg(F) = -n$. We conclude by (3) in Lemma \ref{lem_Hopf_lifting}. 
\end{proof}

\section{Symmetric minimizers are smooth harmonic maps}
In this section, we recall the notions of weakly harmonic and stationary harmonic maps into
$\S^2$. We describe their variational characterizations, and then we provide our main existence and regularity result for symmetric minimizers. 

\subsection{Weakly harmonic and stationary harmonic maps}
Let $(M,g)$ be a compact, boundaryless smooth $3$-dimensional
Riemannian manifold. We define
$$
W^{1,2}(M,\S^2)\doteq \big\{f\in W^{1,2}(M,\R^3):|f|=1 \text{ a.e.\ on }M\big\}.
$$
For $f\in W^{1,2}(M,\S^2)$, its {\em Dirichlet energy} is
$$
E(f)\doteq\frac12\int_M|d f|^2 d\mu,
$$
where $d\mu$ is the Riemannian volume measure and the norm of the weak differential $df$
is induced by $g$ and the Euclidean metric. A map $f\in W^{1,2}(M,\S^2)$ is called
{\em weakly harmonic} if
$$
\int_M\big(\langle df,d\varphi\rangle-|df|^2\langle f,\varphi\rangle\big)d\mu=0
$$
for every $\varphi\in C^\infty(M,\R^3)$.
Equivalently,
$$
f=(f^1,f^2,f^3) \ : \ M \to\S^2\hookrightarrow\R^3
$$
satisfies
$$
\Delta f^{\alpha}+|df|^2f^{\alpha}=0,\quad\alpha\in\{1,2,3\},
$$
in the sense of distributions, where $\Delta=\operatorname{div}\nabla$ acts component-wise. This equation expresses criticality under variations of the values of $f$ 
within the target sphere. More precisely, for every
$\varphi\in C^\infty(M,\R^3)$, consider
$$
f_t=\frac{f+t\varphi}{|f+t\varphi|},
$$
which is well defined for sufficiently small $|t|$.
Its initial velocity is
$$
\frac{d}{dt}\Big|_{t=0}f_t=\varphi-\langle f,\varphi\rangle f.
$$
Using $\langle f,df\rangle=0$ a.e., we obtain
$$
\frac{d}{d t}\Big|_{t=0}E(f_t)=\int_M\left(\langle df,d\varphi\rangle-|df|^2\langle f,\varphi\rangle
\right)d\mu.
$$
Thus weak harmonicity is equivalent to the vanishing of these first variations.
A weakly harmonic map $f$ is called {\em stationary} if it is also critical
under variations of the domain. Namely, for every smooth vector field $X$ on $M$ with associated flow $\varphi_t:M\to M$, $t\in\R$, we require
$$
\frac{d}{dt}\Big|_{t=0}E(f\circ\varphi_t)=0.
$$
A change of variables using $\varphi_0=\operatorname{id}_M$ and $\varphi_t'=X\circ\varphi_t$ gives
$$
\frac{d}{dt}\Big|_{t=0}E(f\circ\varphi_t)
=-\int_M\langle T_f,\nabla X\rangle\,d\mu,
$$
where $T_f$ is the {\em stress-energy tensor} of $f$ defined by
$$
T_f\doteq\frac12|df|^2g-f^*g_{\S^2}.
$$
In a local orthonormal frame
$\{e_1,e_2,e_3\}$,
$$
\langle T_f,\nabla X\rangle = \frac12|df|^2\operatorname{div}X
-\sum_{i=1}^{3}\langle df(e_i),df(\nabla_{e_i}X)\rangle.
$$
Consequently, a weakly harmonic map is stationary
if and only if
$$
\operatorname{div}T_f=0
$$
in the sense of distributions. For smooth $f$, one has
$$
(\operatorname{div}T_f)(X)=-\langle\Delta f,df(X)\rangle.
$$
If $f$ is harmonic, the right-hand side vanishes
because
$$\Delta f=-|df|^2f \and \langle f,df\rangle=0.$$ Hence every smooth harmonic map is stationary,
whereas for weakly harmonic maps which have just Sobolev regularity stationarity is an additional requirement.

\subsection{Partial regularity and smoothness}
Evans established partial regularity for stationary harmonic maps from Euclidean domains into
spheres; see \cite[Theorem~1 and Remark~(ii), p.~103]{Evans1991}. Bethuel extended this result to maps between closed Riemannian manifolds; see
\cite[Theorem~I.1]{Bethuel1993}. Before stating the partial regularity theorem, for $f\in W^{1,2}(M,\S^2)$ we define
\[\mathcal{S}_f\doteq \left\{x\in M:
\begin{gathered}
\text{there is no open neighborhood $U$ of $x$ on which $f$}\\
\text{admits a smooth representative}
\end{gathered}
\right\}.\]
By definition, the regular set $M\backslash  \mathcal{S}_f$ is open, so $\mathcal{S}_f$ is closed. We denote by $\mathcal H^1$ the one-dimensional Hausdorff measure with respect to the Riemannian distance on $M$.

\begin{theorem}[Theorem I.1 in \cite{Bethuel1993}]
\label{thm:partial-regularity}
Let $(M,g)$ be a closed smooth $3$-dimensional Riemannian manifold, and let
$f\in W^{1,2}(M,\S^2)$ be a stationary harmonic map. Then its singular set $\mathcal{S}_f$
is closed and satisfies
$$
\mathcal H^1(\mathcal{S}_f)=0.
$$
\end{theorem}



\subsection{Existence of equivariant minimizers}
We consider minimization of the Dirichlet energy under prescribed symmetries of the domain and
target. We will show that minimizers in these
equivariant classes are weakly harmonic and
stationary with respect to arbitrary variations.
In dimension three, partial regularity then
yields smoothness when every group orbit has
positive dimension.

Let $(M,g)$ be a closed smooth $3$-dimensional Riemannian manifold and let $K$ be a compact
Lie group, with identity element $e$, acting isometrically on $M$ via 
\[
a \ : \ K\times M\to M, \qquad a(\gamma,x) \doteq a_\gamma(x) 
\]
$$
a_e=\operatorname{id}_M,\qquad a_{\gamma\delta}=a_\gamma\circ a_\delta, \qquad a_\gamma^*g=g
$$
for every $\gamma,\delta\in K$. The orbit of a point $x\in M$
is the set
$$
Kx\doteq\{a_\gamma(x):\gamma\in K\}.
$$
On the target $\S^2$, likewise consider the isometric action given by a smooth orthogonal representation $b:K\to O(3)$, $\gamma \mapsto b_\gamma$.

A map $f\in W^{1,2}(M,\S^2)$ is called {\em $K$-equivariant} if, for every $\gamma\in K$, it
holds
$$
f(a_\gamma x)=b_\gamma f(x)\qquad\text{for a.e. }\,x\in M.
$$

We are ready to state our main theorem of this section.

\begin{proposition}\label{prop:symmetric-minimizer}
Let $(M,g)$ and $K$ be as above. If $K$ is compact and the class
$$
\mathcal E_K
\doteq
\left\{
f\in W^{1,2}(M,\S^2) \ : \ \text{$f$ is $K$-equivariant}\right\}
$$
is nonempty, then the functional $E$ attains its minimum on $\mathcal E_K$.
Every minimizer in $\mathcal{E}_K$ is weakly harmonic and stationary. Moreover, if we assume that
\[\text{dim} ~ Kx>0, \ \ \forall ~x\in M,\]
then every minimizer admits a smooth representative
that is pointwise $K$-equivariant.
\end{proposition}

\begin{proof}
{\em Existence.}
Let $\{f_j\}\subset\mathcal E_K$ be a minimizing sequence. As
$$
\|f_j\|_{L^2(M)}^2=\operatorname{Vol}(M),
$$
the energy bound implies boundedness in
$W^{1,2}(M,\R^3)$.
By weak compactness and the Rellich theorem, after passing to a subsequence, we have
$$
f_j\rightharpoonup f \quad\text{in }W^{1,2}(M,\R^3) \and f_j\to f
\quad\text{in }L^2(M,\R^3)
\text{ and a.e.}
$$
It follows that $|f|=1$ a.e. For every $\gamma\in K$, the fact that $a_\gamma$ and $b_\gamma$ are isometries gives
$$
\|f\circ a_\gamma-b_\gamma f\|_{L^2(M)}\leq \|(f-f_j)\circ a_\gamma\|_{L^2(M)}
+\|b_\gamma(f_j-f)\|_{L^2(M)}=2\|f_j-f\|_{L^2(M)}\rightarrow 0.
$$
Thus $f\in\mathcal E_K$.
The weak lower semi-continuity of the Dirichlet
energy yields
$$
E(f)\leq\liminf_{j\to\infty}E(f_j) =\inf_{\mathcal E_K}E,
$$
so $f$ is a minimizer.
In the remainder of the proof, let $f$ be any
minimizer in $\mathcal E_K$.

\medskip
{\em Weak harmonicity.}
For $\varphi\in C^\infty(M,\R^3)$, set
$$
L_f(\varphi)\doteq \int_M \left(\langle df,d\varphi\rangle-|df|^2\langle f,\varphi\rangle
\right)d\mu.
$$
We prove that $L_f(\varphi)=0$ for every such
$\varphi$. To this aim, we cannot directly exploit Palais' principle of symmetric criticality since $W^{1,2}(M, \S^2)$ is not a Banach manifold, and we have to work out an ad-hoc method, following \cite{DMP2024}. Denote by $d\gamma$ the normalized Haar measure of $K$ (the unique bi-invariant measure on $K$ with total volume $1$). Define
$$
\varphi_\gamma \doteq b_\gamma^{-1}\varphi\circ a_\gamma
\and
\overline\varphi \doteq\int_K\varphi_\gamma\,d\gamma.
$$
The smoothness of the actions and compactness of $K$ imply that $\overline\varphi$ is smooth.
Moreover, $\bar{\varphi}$ is equivariant: using the right invariance of Haar measure, with the
change of variable $\gamma'=\gamma\delta$, we have
$$
\overline\varphi(a_\delta x)=\int_K b_\gamma^{-1}\varphi(a_{\gamma\delta}x)\,d\gamma=b_\delta
\int_K b_{\gamma'}^{-1}\varphi(a_{\gamma'}x)\,d\gamma'=b_\delta\overline\varphi(x).
$$
For sufficiently small $|t|$, consider
$$
f_t=\frac{f+t\overline\varphi}{|f+t\overline\varphi|}.
$$
The denominator is bounded below by $1/2$ a.e. Moreover, orthogonality of the target action and
equivariance of $f$ and $\overline\varphi$ imply that $f_t\in\mathcal E_K$.
The Sobolev chain rule therefore gives
$$
|df_t|+|\partial_td f_t| \leq C(1+|df|)
$$
for sufficiently small $|t|$. Consequently, differentiation of the energy under
the integral sign is justified by dominated convergence.
Using
$$
\frac{d}{dt}\Big|_{t=0}f_t=\overline\varphi-\langle f,\overline\varphi\rangle f
$$
and $\langle f,d f\rangle=0$ a.e., minimality
yields
$$
0=\frac{d}{dt}\Big|_{t=0}E(f_t)=L_f(\overline\varphi).
$$
We next remove the symmetry restriction on the test function.
For each element $\gamma\in K$, differentiating the equivariance identity in the Sobolev sense gives
$$
d f_{a_\gamma x}\circ(d a_\gamma)_x=b_\gamma\circ df_x
\qquad\text{for a.e.\ }\,x\in M.
$$
As $a_\gamma$ and $b_\gamma$ are isometries, this also implies
$$
|df|^2\circ a_\gamma=|df|^2 \qquad\text{a.e.}
$$
Together with the formula for $\varphi_\gamma$, these identities give
$$
L_f(\varphi_\gamma)=\int_M\left(\langle df,d\varphi\rangle
-|df|^2\langle f,\varphi\rangle\right)\circ a_\gamma\,d\mu=L_f(\varphi).
$$
The last equality follows by change of variables. By linearity and Fubini's theorem,
$$
L_f(\overline\varphi)=\int_KL_f(\varphi_\gamma)\,d\gamma=L_f(\varphi).
$$
Hence $L_f(\varphi)=0$ for every smooth $\varphi$, proving weak harmonicity.

{\em Stationarity.} We first justify the inner variation formula at
Sobolev regularity. Let $Y$ be a smooth vector field on $M$, and
denote its flow by $\psi_t^Y$. A change of variables gives
$$
E(f\circ\psi_t^Y)=E_{g_t}(f),
$$
where $E_{g_t}$ is the energy functional with respect to the metric
$$
g_t\doteq (\psi_{-t}^Y)^*g.
$$
In particular,
$$
\frac{d}{dt}\Big|_{t=0}g_t=-\mathcal L_Yg.
$$
In local coordinates, the energy density with respect to $g_t$ is given by
$$
\frac12g_t^{ij}\langle\partial_i f,\partial_j f\rangle\sqrt{\det(g_t)}\,d x.
$$
Its $t$-derivative involves only derivatives of the smooth metric coefficients and is bounded
by an integrable multiple of $|df|^2$. Differentiation under the integral sign therefore
gives
\begin{equation}\label{eq_inner_L2}
\frac{d}{dt}\Big|_{t=0}E_g(f\circ\psi_t^Y)
=-\frac12\int_M\langle T_f,\mathcal L_Yg\rangle\,d\mu
=-\int_M\langle T_f,\nabla Y\rangle\,d\mu,
\end{equation}
where
$$
T_f=\frac12|df|^2g-f^*g_{\S^2}.
$$
The last equality uses the symmetry of $T_f$. The Sobolev equivariance identity established
above implies
$$
a_\gamma^*(f^*g_{\S^2})
=(f\circ a_\gamma)^*g_{\S^2}
=(b_\gamma f)^*g_{\S^2}
=f^*g_{\S^2}.
$$
Together with $a_\gamma^*g=g$ and the invariance
of $|d f|^2$, this proves
\begin{equation}\label{eq_inva}
a_\gamma^*T_f=T_f
\qquad\text{for every }\gamma\in K,
\end{equation}
as an identity of $L^1$-tensors. Now let $X$ be an arbitrary smooth vector field on $M$,
and define
$$
\overline X(x)\doteq \int_K\big((d a_\gamma)_x\big)^{-1}X(a_\gamma x)\,d\gamma
=\int_K(a_\gamma^*X)(x)\,d\gamma.
$$
The vector field $\overline X$ is smooth. Right invariance of the Haar measure gives
$$
a_\delta^*\overline X=\overline X\qquad\text{for every }\delta\in K.
$$
Thus its flow $\psi_t^{\overline X}$ commutes with every $a_\gamma$, by uniqueness of integral 
curves. Consequently,
$$
f\circ\psi_t^{\overline X}\in\mathcal E_K.
$$
Minimality and \eqref{eq_inner_L2} yield
$$
\int_M\langle T_f,\nabla\overline X\rangle\,d\mu=0.
$$
Because $a_\gamma$ is an isometry, it preserves the Levi-Civita connection, i.e.,
$$
\nabla(a_\gamma^*X)=a_\gamma^*(\nabla X).
$$
Using this identity, \eqref{eq_inva}, and change
of variables, we obtain
$$
\begin{aligned}
\int_M
\langle T_f,\nabla\overline X\rangle\,d\mu
&=
\int_K\int_M\langle a_\gamma^*T_f,a_\gamma^*(\nabla X)\rangle\,d\mu\,d\gamma
=
\int_K\int_M
\big(\langle T_f,\nabla X\rangle\circ a_\gamma\big)
\,d\mu\,d\gamma\\
&=
\int_M\langle T_f,\nabla X\rangle\,d\mu.
\end{aligned}
$$
These computations are valid directly for $T_f\in L^1$, because $\nabla X$ is smooth, so Fubini's theorem applies.
We conclude that
$$
\frac{d}{dt}\Big|_{t=0}E(f\circ\psi_t^X)
=-\int_M\langle T_f,\nabla X\rangle\,d\mu=0
$$
for every smooth vector field $X$. Thus $f$ is stationary.

{\em Smoothness.}
Assume now that every $K$-orbit has positive
dimension. By Theorem~\ref{thm:partial-regularity},
the singular set $\mathcal{S}_f$ satisfies
$$
\mathcal H^1(\mathcal{S}_f)=0.
$$
We verify that $\mathcal{S}_f$ is $K$-invariant.
Suppose that $f$ has a smooth representative $v$
on an open set $U\subset M$.
For every $\gamma\in K$, equivariance implies that
$$
y\mapsto b_\gamma v(a_\gamma^{-1}y)
$$
is a smooth representative of $f$ on $a_\gamma(U)$. Hence the regular set, and therefore its 
complement, is invariant under $K$. If $x\in\mathcal{S}_f$, it follows that $Kx\subset\mathcal{S}_f$.
An orbit of a smooth compact Lie group action is a smooth embedded submanifold. As $Kx$ has 
positive dimension, it contains a smooth embedded arc of positive length. Thus
$$
0<\mathcal H^1(Kx)\leq\mathcal H^1(\mathcal{S}_f)=0,
$$
a contradiction. Therefore $\mathcal{S}_f=\varnothing$, and $f$ admits a smooth representative on all of $M$. For this representative, the maps
$f\circ a_\gamma$ and $b_\gamma f$ are continuous
and agree almost everywhere, so they agree
everywhere for every $\gamma\in K$.
This completes the proof.
\end{proof}

\begin{theorem}\label{prop:existence}
The energy attains its minimum on $\mathcal X_n$. Every minimizer is a non-constant smooth harmonic map.
\end{theorem}

\begin{proof}
Fix $n\geq1$ and set $K=\S^1\times\mathbb{Z}/ 2\mathbb{Z}$.
For $\gamma=(e^{it},\varepsilon)\in K$, define
$$
a_\gamma(z_1,z_2)=\big(e^{it}z_1,(-1)^\varepsilon e^{int}z_2\big)
\and
b_\gamma(w,s)=\big(e^{2int}w,(-1)^\varepsilon s\big).
$$
These formulas define a (smooth) isometric action of $K$ on $\S^3$ and a smooth orthogonal
representation of $K$ on $\R^3$.
The class of $K$-equivariant maps is precisely
$\mathcal X_n$, because
$$
a_{(e^{it},0)}=\varrho_t,\qquad
a_{(1,1)}=h,\qquad
b_{(e^{it},0)}=R_{2nt},\qquad
b_{(1,1)}=\sigma.
$$
By Lemma~\ref{lem:nonempty}, this class is nonempty and contains no constant map.
The generating vector field of the circle action on $\S^3$ is
$$
\xi_{(z_1,z_2)}=(iz_1,inz_2).
$$
As $n\geq1$, we have
$$
|\xi|^2=|z_1|^2+n^2|z_2|^2
\geq |z_1|^2+|z_2|^2=1.
$$
Consequently, each $K$-orbit has positive dimension.
Proposition~\ref{prop:symmetric-minimizer} therefore implies that the energy attains its
minimum on $\mathcal X_n$ and that every minimizer admits a smooth harmonic
representative. Every such map is non-constant because $\mathcal X_n$ contains no constant map.
\end{proof}

\section{Proof of the main theorem}
Fix $n\geq1$. By Theorem~\ref{prop:existence}, there exists a non-constant smooth harmonic
minimizer $f_n\in\mathcal X_n$. Theorem~\ref{prop:topology} gives
$$
{\rm Hopf}(f_n)=-n.
$$
Consider the isometry $\phi:\S^3\to\S^3$ given by
$$
\phi(z_1,z_2)=(\overline{z_1},z_2).
$$
This map reverses orientation, so $\deg(\phi)=-1$. Precomposition with a domain isometry preserves
harmonicity. Therefore $f_n\circ \phi$ is also harmonic, and the composition formula for the
Hopf invariant gives
$$
{\rm Hopf}(f_n\circ \phi)=(\deg (\phi))\,{\rm Hopf}(f_n)=n.
$$
Finally, constant maps are harmonic and have Hopf invariant zero. Thus every integer is
realized as the Hopf invariant of a smooth harmonic map between the round spheres.
Moreover, by Proposition \ref{nonHopf}, for any $n\in \mathbb{Z}$ with $|n|\geq 2$ the smooth harmonic map we obtained above cannot factor through the Hopf fibration.

\end{document}